\UseRawInputEncoding
\documentclass[12pt, reqno]{amsart}
\usepackage[margin=1in]{geometry}
\usepackage{amssymb,latexsym,amsmath,amscd,amsfonts}
\usepackage{latexsym}
\usepackage[mathscr]{eucal}
\usepackage{bm}
\usepackage{mathptmx}
\usepackage{amssymb}
\usepackage{amsthm}
\usepackage{dcolumn}
\usepackage[all]{xy}
\usepackage{enumitem}
\usepackage[utf8]{inputenc}
\usepackage{calligra}
\usepackage{amsmath,amssymb,amsthm,mathtools}
\usepackage{mathrsfs}
\usepackage{hyperref}

\hypersetup{
	colorlinks=true,
	linkcolor=blue,
	citecolor=blue,
	urlcolor=blue
}

\newtheorem{theorem}{Theorem}[section]
\newtheorem{lemma}[theorem]{Lemma}
\newtheorem{proposition}[theorem]{Proposition}

\theoremstyle{definition}

\theoremstyle{remark}

\newcommand{\D}{\mathbb D}
\newcommand{\T}{\mathbb T}
\newcommand{\C}{\mathbb C}
\newcommand{\G}{\mathbb G}

\newcommand{\norm}[1]{\left\lVert #1\right\rVert}

\def\textmatrix#1&#2\\#3&#4\\{\bigl({#1 \atop #3}\ {#2 \atop #4}\bigr)}
\def\dispmatrix#1&#2\\#3&#4\\{\left({#1 \atop #3}\ {#2 \atop #4}\right)}
\newcommand{\beg}{\begin{equation}}
	\newcommand{\eeg}{\end{equation}}
\newcommand{\ben}{\begin{eqnarray*}}
	\newcommand{\een}{\end{eqnarray*}}

\numberwithin{equation}{section} \theoremstyle{definition}

\newcommand{\N}{\mathbb{N}}

\newcommand{\HS}{\mathcal{H}}

\newcommand{\DC}{\overline{\mathbb{D}}}

\def\textmatrix#1&#2\\#3&#4\\{\bigl({#1 \atop #3}\ {#2 \atop #4}\bigr)}
\def\dispmatrix#1&#2\\#3&#4\\{\left({#1 \atop #3}\ {#2 \atop #4}\right)}

\begin{document}
	
	\title[Failure of rational dilation on the symmetrized $d$-disc for $d \geq 3$ and generalization]{Failure of rational dilation on the symmetrized $d$-disc for $d \geq 3$ and generalization}
	
	\author[Pal]{SOURAV PAL}
	
	\author[Tomar]{NITIN TOMAR}
	
	\address[Sourav Pal]{Mathematics Department, Indian Institute of Technology Bombay,
	Powai, Mumbai - 400076, India.} \email{souravmaths@gmail.com, sourav@math.iitb.ac.in}

	\address[Nitin Tomar]{Statistics and Mathematics unit, Indian Statistical Institute Bangalore, Karnataka - 560059, India.} \email{tomarnitin414@gmail.com, nitin\_pd@isibang.ac.in}	
	
	

\begin{abstract}
One of the most difficult problems in operator theory is to determine the success or failure of rational dilation on the closure of a bounded domain $\Omega \subset \mathbb C^d$. It questions if every commuting $d$-tuple of bounded Hilbert space operators $T=(T_1, \dots, T_d)$, for which $\overline \Omega$ is a spectral set, admits a normal $b\overline{\Omega}$-dilation, which is equivalent to asking if $\overline \Omega$ also a complete spectral set for $T$. In this article, we show by a family of counter examples that rational dilation fails on the closure of the symmetrized polydisc  $\mathbb G_d$ for every $d\geq3$. Capitalizing on the methods developed for $\G_d$, we prove that rational dilation fails on the family of domains
$\{\Theta(m,p,d): m, p, d \in\N, \ d\geq 3,\ p \ \text{divides} \ m\}$, which generalizes the family of symmetrized polydiscs $\{\G_d: d \geq 3\}$.
 \end{abstract} 
	
	\maketitle

\section{Introduction}

\noindent Throughout the article, all operators are bounded linear maps on complex Hilbert spaces. We use $\mathbb C$, $\mathbb D$ and $\mathbb T$ to denote the complex plane, the open unit disc and the unit circle, respectively. For a Hilbert space $\mathcal H$, let $\mathcal B(\mathcal H)$ be the algebra of operators on $\mathcal H$. We write $I_{\mathcal H}$ for its identity and $I_n$ for the identity matrix in the matrix algebra $M_n(\mathbb C)$. When the underlying space is clear, we simply write $I$ for the identity. Let $S_d$ be the permutation group of order $d!$ and $e$ be its identity. 

\smallskip 

Let $K$ be a compact subset of $\mathbb C^d$ and let $\underline T=(T_1,\dotsc,T_d)$ be a commuting $d$-tuple of operators on a Hilbert space $\mathcal H$. We denote its Taylor joint spectrum by $\sigma_T(\underline T)$ and assume that $\sigma_T(\underline T)\subseteq K$. The algebra of rational functions with no singularities on $K$ is denoted by $\operatorname{Rat}(K)$. The rational functional calculus assigns to each $f=p/q\in\operatorname{Rat}(K)$, the operator
$
f(\underline T)=p(\underline T)q(\underline T)^{-1}.
$
In particular, it determines a unital algebra homomorphism 
\[
\rho_{\underline T}:\operatorname{Rat}(K) \to \mathcal B(\mathcal H), \quad \rho_{\underline T}(f)=f(\underline T).
\]
The set $K$ is said to be a \textit{spectral set} for $\underline T$ if the von Neumann's inequality holds on $K$, that is, 
\[
\|f(\underline T)\|
\leq \|f\|_{\infty,K}
=\sup\{|f(\lambda)|: \lambda \in K\}
\]
for every $f\in\operatorname{Rat}(K)$, which is equivalent to the contractivity of $\rho_{\underline T}$. For $n \in \N$, we equip the matrix-valued rational algebra $M_n(\operatorname{Rat}(K))$ with the norm
\[
\|F\|_{\infty, K}
=
\sup\{\|F(\lambda)\|_{M_n(\mathbb C)}: \lambda \in K\}.
\]
We call the compact set $K$ a \emph{complete spectral set} for $\underline T$ if $\|F(\underline T)\|\leq \|F\|_{\infty, K}$ for every $n\in \N$ and $F=[f_{ij}]\in M_n(\operatorname{Rat}(K))$, where $F(\underline T)=[f_{ij}(\underline T)]$. Equivalently, the latter inequality means that the homomorphism $\rho_{\underline T}$ is completely contractive. A $\mathcal B(\mathcal H)$-valued linear map $\rho$ acting on an operator space (a closed linear subspace of the algebra of
operators on a Hilbert space) $V$ is said to be \textit{contractive} if $\|\rho(v)\|\leq \|v\|$ for every $v\in V$. The map $\rho$ is said to be \textit{completely contractive} if the
$n$-th amplification of $\rho$ given by 
\[
\rho^{(n)}: M_n(V) \to M_n(\mathcal B(\HS)), \quad [v_{ij}]_{i, j=1}^n \mapsto [\rho(v_{ij})]_{i, j=1}^n
\]
is contractive for every $n \in \N$. Under the canonical identification $M_n(\mathcal B(\mathcal H))\cong \mathcal B(\mathbb C^n\otimes\mathcal H)$, we may equivalently write $\rho^{(n)}=\operatorname{id}_{M_n(\C)}\otimes\rho$. We refer the reader to \cite{Paulsen2002, Pisier2003,  EffrosRuan2000} for the general theory of operator spaces and completely contractive maps. In the light of Arveson's dilation theorem \cite{Arveson1972}, the relationship between contractive and completely contractive homomorphisms is particularly significant for operator theory that leads naturally to the rational dilation problem. For a compact set $K \subset \C^d$, let $C(K)$ denote the algebra of continuous complex-valued functions on $K$ and let $\mathcal A(K)$ be a sub-algebra of $C(K)$ that contains all constant functions and
separates points of $K$. The Shilov boundary for $\mathcal A(K)$ is the smallest closed subset of $K$ on which every function in $\mathcal A(K)$ attains its maximum modulus. When $\mathcal A(K)$ is the closure of the rational algebra, i.e., $\overline{\operatorname{Rat}}(K)$, the Shilov boundary for $\mathcal A$ is called the \textit{distinguished boundary} of $K$ and is denoted by $bK$. A commuting normal tuple $\underline N=(N_1,\dotsc,N_d)$ on a Hilbert space $\mathcal K$ containing $\mathcal H$ is called a \textit{normal $bK$-dilation} (or, a \textit{rational dilation}) of $\underline T$ if $\sigma_T(\underline N) \subseteq bK$ and
\[
f(\underline T)
=
P_{\mathcal H}f(\underline N)|_{\mathcal H}
\]
for every  $f\in\operatorname{Rat}(K)$. Here, $P_{\mathcal H}$ is the orthogonal projection of $\mathcal K$ onto $\mathcal H$. The following theorem of Arveson provides the fundamental connection between complete spectral sets, completely contractive homomorphisms and normal $bK$-dilations.

\begin{theorem}[Arveson, \cite{Arveson1972}]\label{thm_Arveson}
	Let $\underline T=(T_1,\dotsc,T_d)$ be a commuting tuple of operators on a Hilbert space $\mathcal H$ and let $K\subseteq\mathbb C^d$ be compact. Then the following statements are equivalent:
	\begin{enumerate}
		\item $K$ is a complete spectral set for $\underline T$;
		\item The unital algebra homomorphism $\rho_{\underline T}:\operatorname{Rat}(K)\to
		\mathcal B(\mathcal H)$ is completely contractive;
		\item The tuple $\underline T$ admits a normal $bK$-dilation.
	\end{enumerate}
\end{theorem}
The \textit{rational dilation problem} for a compact set $K \subset \C^d$ states the following: does every commuting operator $d$-tuple with $K$ as a spectral set admit a normal $bK$-dilation? In view of Theorem \ref{thm_Arveson}, the rational dilation problem is equivalent to asking whether every commuting $d$-tuple for which $K$ is a spectral set also has $K$ as
a complete spectral set. The success or failure of rational dilation problem is known for several classical domains. The unit disc $\mathbb D$ \cite{SzNagy1953}, the bidisc $\mathbb D^2$ \cite{Ando1963} and the annulus \cite{Agler1985} are among the domains for which the rational dilation succeeds. The authors of \cite{AglerYoung1999} proved the success of rational dilation on the symmetrized bidisc 
\[
\G_2=\{(z_1+z_2, z_1z_2): z_1, z_2 \in \D\}.
\]
An explicit construction of normal $b\Gamma_2$-dilation for operators having the closed symmetrized bidisc $\Gamma_2$ as a spectral set was established by the authors of \cite{BhattPalRoy}. However, there are domains for which rational dilation fails. In this direction, Parrott \cite{Parrott1970} established that rational dilation fails on the tridisc $\mathbb D^3$. The failure of rational dilation has also been proved for triply connected planar domains \cite{Drit_McCullough, Agler_Har_Rap} and for the Euclidean unit ball in $\C^2$ \cite{Misra1990}. Constructions inspired by Parrott's example, commonly described as Parrott-like homomorphisms, have subsequently appeared in several works \cite{Bagchi2002, BagchiMisra, BhattacharyyaMisra2005, Misra1990}. Rational dilation problem for the tetrablock was studied in \cite{PalI}. The operator space techniques were employed in \cite{MandalRay2026} to prove the failure of rational dilation on the tetrablock. More recently, the failure of rational dilation has also been established for the pentablock and the hexablock in \cite{Pal2026Dec}. In this article, our primary objects are the commuting $d$-tuples of operators having the closure $\Gamma_d$ of the symmetrized polydisc $\G_d$ as a spectral set, where 
\begin{align*}
\mathbb{G}_d
=
\left\{
\left(
\sum_{i=1}^d z_i,
\sum_{1\leq i<j\leq d} z_i z_j,
\dotsc,
\prod_{i=1}^d z_i
\right)
:
|z_i|<1,\ i=1,\dotsc,d
\right\}.
\end{align*}
Recall that a polynomial in $d$-variables is said to be \textit{symmetric} if it is invariant under every permutation of its variables. The fundamental theorem of symmetric polynomials asserts that every symmetric polynomial in $d$ variables can be expressed uniquely as a polynomial in the elementary symmetric polynomials. These are denoted by $e_1,\dotsc,e_d$ and are given by
\[
e_k(z_1,\dotsc,z_d)
=
\sum_{1\leq i_1<\cdots<i_k\leq d}
z_{i_1}\cdots z_{i_k}
\]
for $1 \leq k \leq d$. Consequently, the symmetrized polydisc can be expressed as
\[
\mathbb{G}_d
=
\{
(e_1(z),\dotsc, e_d(z))
:
z=(z_1, \dotsc, z_d)\in\mathbb{D}^d
\}=\pi_d(\D^d),
\]
where $\pi_d(z_1, \dotsc, z_d)=\big(e_1(z),\dotsc, e_d(z)\big)$ is the symmetrization map. The closure of $\G_d$ is given by $\Gamma_d=\pi_d(\DC^d)$.  The symmetrized polydisc $\mathbb{G}_d$ arose naturally in the study of the spectral Nevanlinna-Pick interpolation problem, which asks the following: given distinct points $\lambda_1,\dotsc,\lambda_n$ in $\mathbb{D}$ and matrices $B_1,\dotsc,B_n\in M_d(\mathbb{C})$, does there exist a holomorphic function $F:\mathbb{D}\to M_d(\mathbb{C})$ satisfying $F(\lambda_i)=B_i$ for $1\leq i\leq n$ and the spectral radius $r(F(\lambda))$ of $F(\lambda)$ is at most $1$ for every $\lambda\in\mathbb{D}$? The geometry of the spectral unit ball in $M_d(\mathbb{C})$ is central to this interpolation problem giving rise to the symmetrized polydisc $\G_d$. Indeed, if $\lambda_1,\dotsc,\lambda_d$ are the eigenvalues of a matrix $B\in M_d(\mathbb{C})$, then $r(B)<1$ if and only if $\pi_d(\lambda_1,\dotsc,\lambda_d)\in\mathbb{G}_d$. For further details on the complex geometry of $\mathbb{G}_d$ and its connection with the spectral Nevanlinna-Pick interpolation problem, we refer the reader to \cite{AglerYoung1999, AglerI, AglerYoung, Costara2005_II, Edigarian}.  While the success of rational dilation is known for the symmetrized bidisc $\G_2$ (see \cite{AglerYoung1999, BhattPalRoy}), it is not known if the rational dilation succeeds on $\G_d$ for $d \geq 3$. In this article, we study the rational dilation problem on $\G_d$ and prove the following result.

\begin{theorem}
	Rational dilation fails on the symmetrized polydisc $\G_d$ for $d \geq 3$. 
\end{theorem}

This settles the rational dilation for the family $\{\G_d: d \geq 2\}$. The proof proceeds by transferring the failure of complete contractivity of a homomorphism on $H^\infty(\mathbb D^d)$ to the symmetrized polydisc. We briefly discuss the idea of our proof.  We begin by recalling in Section \ref{sec_02} the Parrott's triple \cite{Parrott1970} and a unital contractive algebra homomorphism
	$
	\rho:H^\infty(\mathbb D^3)\to M_4(\mathbb C)
	$
	such that $\rho^{(2)}$ is not contractive (see \cite{Bagchi2002, BagchiMisra}). More precisely, we consider an $M_2(\C)$-valued polynomial $G$ satisfying $\|G\|_{\infty, \DC^d}=1$ and  $\|\rho^{(2)}(G)\|>1$. Having discussed the map $\rho$, we prove our main result in Section \ref{sec_03}. First, we use the map $\rho$ to construct a family of unital contractive homomorphisms $\rho_{r,d}: H^\infty(\D^d) \to M_4(\C)$ and corresponding matrix-valued holomorphic functions $G_{r,d}$ on $\DC^d$ for every $r \in (0, 1)$ such that
	$\|\rho_{r,d}^{(2)}(G_{r,d})\|>\|G_{r,d}\|_{\infty,\DC^d}$.
	Our next step is to symmetrize the map $G_{r, d}$. For this, we consider a polynomial $Q_d$  associated with a particular choice of $\xi \in \T^d$ so that $\|Q_d\|_{\infty, \DC^d} \leq 1$ and $Q_d(z)=1$ for some $z \in \DC^d$ only when $z=\xi$. Define
	\[
	H_{r,N, d}(z)
	=
	\sum_{\sigma\in S_d}
	Q_d(\sigma^{-1}z)^N
	G_{r,d}(\sigma^{-1}z)
	\]
	for $r \in (0, 1)$ and $N \in \N$. Evidently, each $H_{r,N, d}$ is symmetric in the variables $z_1, \dotsc, z_d$, that is, $H_{r,N, d}(\sigma z)=H_{r,N, d}(z)$ for every $z \in \DC^d$ and $\sigma \in S_d$. Here, $\sigma  z=(z_{\sigma(1)}, \dotsc, z_{\sigma(d)})$ for $z=(z_1, \dotsc, z_d) \in \C^d$ and $\sigma \in S_d$. We prove that there exists $c_d \in (0, 1)$ independent of $r$ and $N$ such that
	$
	\|H_{r,N, d}\|_{\infty, \DC^d}
	\leq 1+(d!-1)c_d^N.
	$ 
	Choose $r_N=1-N^{-2}$, we prove for all sufficiently large $N$ that  
	\begin{align}\label{eqn_101}
		\lim_{N \to \infty}\rho_{r_N,d}^{(2)}(H_{r_N, N, d})= \rho^{(2)}(G) \quad \text{and} \quad 	\left\|\rho_{r_N,d}^{(2)}(H_{r_N, N, d})\right\|
	>
	\left\|H_{r_N, N, d}\right\|_{\infty, \DC^d},
	\end{align}
where convergence is in the operator norm. An application of analytic Chevalley-Shephard-Todd theorem from \cite{Biswas_2022} guarantees the existence of a matrix-valued map $F_{r,N, d}$ holomorphic on a neighbourhood of $\Gamma_d$ such that
	$
	H_{r,N, d}=F_{r,N, d}\circ\pi_d.
	$
 We now complete our construction of the desired commuting operator tuple associated with $\G_d$. To do so, fix a sufficiently large $N \in \N$ so that \eqref{eqn_101} holds. Define
	$T_j=\rho_{r_N,d}(z_j)$ and $S_j=e_j(T_1,\dotsc,T_d)$, where $z_j$ is the $j$-th coordinate function and $e_j$ is the $j$-th elementary symmetric polynomial for $1 \leq j \leq d$. Clearly, $\underline S=(S_1,\dotsc,S_d)$ is a commuting operator tuple. The contractivity of $\rho_{r_N,d}$ implies that $\Gamma_d$ is a spectral set for $\underline S$. Using the factorization $H_{r,N, d}=F_{r,N, d}\circ\pi_d$ and the strict matrix-valued norm inequality in \eqref{eqn_101}, we have
	\[
	\|F_{r_N,N, d}(S_1,\dotsc,S_d)\|
	>
	\sup_{w\in\Gamma_d}
	\|F_{r_N,N, d}(w)\|.
	\]
Consequently, the rational dilation fails on $\G_d$ for $d \geq 3$. We also consider the family of domains
\[
\Theta(m, p, d)=
\left\{
\bigl(e_1(z_1^m,\dotsc,z_d^m),\dotsc,e_{d-1}(z_1^m,\dotsc,z_d^m),(z_1\cdots z_d)^{m/p}\bigr):
z_1,\dotsc,z_d\in\mathbb D 
\right\} \subseteq \C^d,
\]
introduced by the authors of \cite{Gargi-Subrata}, where $p$ is a fixed divisor of given $m \in \N$. The above family of domains contains the symmetrized polydisc for $m=p=1$. The domain $\Theta(m, p, d)$ was studied in \cite{Biswas_2024} from operator theoretic perspective. Moving a step further, we prove in Section \ref{sec_04} the failure of rational dilation on $\Theta(m, p, d)$ for $d \geq 3$. Since the proofs in Section \ref{sec_04} follow the similar arguments as in Section \ref{sec_03}, we mention only the necessary changes in the proof.

\section{A contractive representation of the tridisc algebra}\label{sec_02}

\noindent In this section, we recall a construction of a contractive algebra homomorphism on $H^\infty(\mathbb D^3)$ that is not completely contractive. The construction originates from Parrott's example \cite{Parrott1970} and was further developed in \cite{Bagchi2002, BagchiMisra}. We include its relevant details as the particular form of this homomorphism will be used in the next section to prove the failure of rational dilation on $\mathbb G_d$ for $d\geq 3$.

\smallskip 
 
 Parrott \cite{Parrott1970} proved that rational dilation fails on the tridisc $\D^3$. We recall its  details from \cite{Nagybook}. Consider the self-adjoint non-commuting unitaries given by
\begin{equation}\label{eqn_U_V}
U=
\begin{pmatrix}
	1&0\\
	0&-1
\end{pmatrix}
\quad \text{and} \qquad
V=
\begin{pmatrix}
	0&1\\
	1&0
\end{pmatrix}.
\end{equation}
Put $(W_1, W_2, W_3)=(I, U, V)$ and consider the triple acting on $\HS=\C^2 \oplus \C^2$ defined as
\begin{equation}\label{eqn_Parrott_eg}
(T_1, T_2, T_3)=
\left(\begin{pmatrix}
	0&0\\
	W_1&0
\end{pmatrix}, \begin{pmatrix}
0&0\\
W_2&0
\end{pmatrix}, \begin{pmatrix}
0&0\\
W_3&0
\end{pmatrix} \right).
\end{equation}
Then $T_iT_j=0$ for $1 \leq i, j \leq 3$. The closed tridisc $\overline \D^3$ is a spectral set for the commuting triple $(T_1,T_2,T_3)$ but it is not a complete spectral set. The reader is referred to \cite{Parrott1970, Nagybook} for further details. Next, we recall the construction of a certain family of algebra homomorphisms from \cite{BagchiMisra, Misra1990}. Let $\Omega\subseteq\mathbb C^d$ be a domain and let $w\in \Omega$. Given $A_1, \dotsc, A_d \in M_n(\C)$, write $\underline{A}=(A_1,\dotsc,A_d)$ and consider the map $\rho:H^\infty(\Omega) \to M_{2n}(\C)$ given by
\begin{equation*}
\rho(f)
=
\begin{pmatrix}
	f(w)I_n & 0\\
	\displaystyle \sum_{i=1}^d
	\frac{\partial f}{\partial z_i}(w)A_i & f(w)I_n
\end{pmatrix},
\end{equation*}
which is a unital algebra homomorphism. Such homomorphisms are referred to as \textit{Parrott-like homomorphisms} in the literature. We now focus on the Parrott-like homomorphism corresponding to the triple $(W_1, W_2, W_3)=(I, U, V)$ as in \eqref{eqn_U_V}, which is given by
\begin{equation}\label{rho-definition}
\rho: H^\infty(\D^3) \to M_4(\C), \quad \rho(f)=
\begin{pmatrix}
	f(0)I_2&0\\[2mm]
	\displaystyle\sum_{j=1}^3
	\frac{\partial f}{\partial z_j}(0)W_j
	&f(0)I_2
\end{pmatrix}.
\end{equation}
It is easy to see that $\rho(z_j)=T_j$ for $1 \leq j \leq 3$. It follows from Theorem 4.3 in \cite{Bagchi2002} that $\rho$ is contractive but $\rho^{(2)}$ is not contractive. We briefly discuss the arguments in this direction as they shall be used further in the sequel. To begin with, we recall a standard block-matrix criterion for contractions, which states that
	\begin{equation}\label{block-criterion}
	\left\|
	\begin{pmatrix}
		aI&0\\
		B&aI
	\end{pmatrix}
	\right\|\leq1
	\quad \text{if and only if} \quad
	\norm{B}\leq1-|a|^2
	\end{equation}
	for every $a \in \C$ and an operator $B$. Now, suppose  $\|f\|_{H^\infty(\D^3)}\leq1$. The Schwarz-Pick type inequality on $\D^3$ (see Rudin \cite{Rudin}, p. 179) gives that
	\[
	\sum_{j=1}^3
	\left|
	\frac{\partial f}{\partial z_j}(0)
	\right|
	\leq1-|f(0)|^2 \quad \text{and so,} \quad 	\left\|
	\sum_{j=1}^3
	\frac{\partial f}{\partial z_j}(0)W_j
	\right\|
	\leq
	\sum_{j=1}^3
	\left|\frac{\partial f}{\partial z_j}(0)\right|
	\leq1-|f(0)|^2.
	\]
It now follows from \eqref{block-criterion} that $\|\rho(f)\| \leq 1$ and thus, $\rho$ is contractive. Next, we discuss a matrix-valued polynomial which leads to the failure of complete contractivity of $\rho$. We capitalize on the polynomial used in the proof of Theorem 4.3 in \cite{Bagchi2002} for our choice of such a polynomial. Define
\begin{equation}\label{G-definition}
G(z_1,z_2,z_3)
=\frac1{\sqrt6}\left(z_1W_1+z_2W_2+z_3W_3\right)=
\frac1{\sqrt6}
\begin{pmatrix}
	z_1+z_2&z_3\\
	z_3&z_1-z_2
\end{pmatrix}.
\end{equation}
We claim that $\|G\|_{\infty, \DC^3}=1$. Let $(z_1, z_2, z_3) \in \T^3$ and put $x=\overline{z}_1z_2$ and $y=\overline{z}_1z_3$.  Then 
	\[
	G(z_1,z_2,z_3)
	=
	\frac{z_1}{\sqrt6}M(x, y), \quad \text{where} \quad M(x, y)=
	\begin{pmatrix}
		1+x&y\\
		y&1-x
	\end{pmatrix}.
	\]
It is not difficult to see that $\operatorname{tr}(M(x,y)^*M(x,y))=6$ and thus $\|M(x, y)\| \leq \sqrt{6}$. Consequently, $\|G(z_1, z_2, z_3)\| \leq 1$ for every $(z_1, z_2, z_3) \in \T^3$. By maximum modulus principle, $\|G\|_{\infty, \DC^3} \leq 1$. Let $(z_1, z_2, z_3)=(1, e^{i\pi/6}, e^{-i\pi/6})$. Then 
\[
G(z_1, z_2, z_3)=\frac{1}{\sqrt 6}	\begin{pmatrix}
	1+z_2& z_3\\
	z_3&1-z_2
\end{pmatrix}.
\] 
In this case, $\operatorname{tr}(G(z_1, z_2, z_3)^*G(z_1, z_2, z_3))=1$ and $\det(G(z_1, z_2, z_3)^*G(z_1, z_2, z_3))=0$. Hence, the singular values of $G(z_1, z_2, z_3)$ are $0$ and $1$. Thus, $\|G(z_1, z_2, z_3)\|=1$ and so,  $\|G\|_{\infty, \DC^3}=1$. Next, we show that $\rho$ is not completely contractive. To this end, we show that 
\[
\|\rho^{(2)}(G)\|=\sqrt{\frac32}.
\]
As $G(z_1, z_2, z_3)=(z_1W_1+z_2W_2+z_3W_3)\slash \sqrt{6}$, we have that $G(0)=0$ and $\displaystyle \frac{\partial G}{\partial z_j}(0)=W_j \slash \sqrt{6}$. Then
\[
\rho^{(2)}(G)=\begin{pmatrix}
	G(0)\otimes I&0 \\[2mm]
	\displaystyle\sum_{j=1}^3
	\frac{\partial G}{\partial z_j}(0) \otimes W_j
	&G(0)\otimes I
\end{pmatrix}=
\frac{1}{\sqrt 6}\begin{pmatrix}
0&0 \\[2mm]
\displaystyle\sum_{j=1}^3
W_j \otimes W_j
&0
\end{pmatrix}=	\frac{1}{\sqrt 6}\begin{pmatrix}
0&0\\
B &0
\end{pmatrix}
\]
with respect to $\C^2\otimes\C^2=\C^2\oplus\C^2$, where 
\[
B=\sum_{j=1}^3
W_j \otimes W_j=\begin{pmatrix}
	2 & 0 & 0 & 1\\
	0 & 0 & 1 & 0\\
	0 & 1 & 0 & 0\\
	1 & 0 & 0 & 2\\
\end{pmatrix}
\]
Note that $B$ is self-adjoint with eigenvalues $3,1,1,-1$ corresponding to the eigenvectors
$e_1+e_4$, $e_1-e_4$, $e_2+e_3$ and $e_2-e_3$, respectively. Then $\|B\|=3$ and so, $\|\rho^{(2)}(G)\|=\|B\|\slash \sqrt{6}=3\slash \sqrt{6}$. Consequently, we have 
	\begin{equation}\label{initial-gap}
	\|\rho^{(2)}(G)\|
	=
	\frac3{\sqrt6}>1=\|G\|_{\infty, \DC^3}.
	\end{equation}
Therefore, the algebra homomorphism $\rho$ as in \eqref{rho-definition} is contractive but not completely contractive. In particular, we have a contractive algebra homomorphism on $H^\infty(\mathbb D^3)$ whose second amplification fails to be contractive. We shall use this specific homomorphism as the starting point for our construction on the symmetrized polydisc in the next section.

\section{Failure of rational dilation on $\G_d$ for $d \geq 3$}\label{sec_03}

\noindent In this section, we prove the failure of rational
dilation on $\mathbb G_d$ for every $d\geq 3$.  The underlying idea is to use Parrott's example \cite{Parrott1970} as a starting point and then pass to the symmetrized polydisc. A direct symmetrization of Parrott's original triple does not provide the desired
counterexample. Indeed, since the components of Parrott's triple satisfy $T_iT_j=0$ for all $i,j$, the elementary symmetric polynomials of degrees greater than one vanish. To overcome this, we first consider the algebra homomorphism $\rho$ as in \eqref{rho-definition}. Capitalizing on the map $\rho$, we consider a family $\{\rho_d, \rho_{r, d}: r \in (0, 1)\}$ of $M_4(\C)$-valued contractive algebra homomorphisms acting on $H^\infty(\D^d)$, which are not completely contractive. This gives commuting $d$-tuples for which the closed polydisc $\DC^d$ is a spectral set but not a complete spectral set. We then apply the symmetrization map $\pi_d$ to one of these tuples to obtain a commuting $d$-tuple for which $\Gamma_d$ is a spectral set but not
a complete spectral set.

\medskip 

Fix $d\geq 3$. Let $\omega=e^{2\pi i/d}$ be a primitive $d$-th root of unity. Put $\xi=(1,\omega,\omega^2,\dotsc,\omega^{d-1})\in\T^d$. Write $\xi=(\xi_1, \dotsc, \xi_d)$. Throughout this section, we fix this particular choice of $\xi$. Define
\begin{equation}\label{peak-function-d}
Q_d(z_1,\dotsc,z_d)
=
(1+\overline{\xi}_1z_1+\dotsc+\overline{\xi}_dz_d)\slash (d+1).
\end{equation}
Evidently,  $|Q_d(z)|\leq 1$ for every  $z\in\overline{\mathbb D}^{d}$. It is not difficult to see that $|Q_d(z)|=1$ if and only if $z=\xi$. For $f\in H^\infty(\D^d)$, define
\begin{equation}\label{rho-d-definition}
	\rho_d(f)=
	\begin{pmatrix}
		f(0)I_2&0\\[2mm]
		\displaystyle\sum_{j=1}^3
		\frac{\partial f}{\partial z_j}(0)W_j
		&f(0)I_2
	\end{pmatrix},
\end{equation}
where $W_1,W_2,W_3$ are as defined in \eqref{eqn_U_V} and the subsequent line. While the homomorphisms $\rho$ as in \eqref{rho-definition} and $\rho_d$ have the same matrix representations, they act on different algebras. In particular, $\rho$ acts on $H^\infty(\mathbb D^3)$ and $\rho_d$ acts on $H^\infty(\mathbb D^d)$.  Moreover, the calculations in Section \ref{sec_02} establishing contractivity and failure of complete contractivity remain unchanged since $\rho_d$ depends only on the first three partial derivatives. The additional variables do not contribute to these calculations. For this reason, $\rho_d$ is a contractive unital algebra homomorphism. We regard the matrix-valued polynomial $G$ defined in \eqref{G-definition} as a function on $\D^d$, independent of the variables $z_4,\dotsc,z_d$. Then
$\|G\|_{\infty,\DC^d}=1$ and $\|\rho_d^{(2)}(G)\|=\sqrt{3\slash 2}$. For $0<r<1$, put $w_r=r\xi=(r\xi_1,\dotsc,r\xi_d)$. Consider the automorphism $\varphi_r$ of $\D^d$ defined by
\[
\varphi_r(z)
=(\varphi_{r, 1}(z_1), \dotsc, \varphi_{r, d}(z_d))
=
\left(
\frac{z_1-r\xi_1}{1-r\overline{\xi}_1z_1},
\dotsc,
\frac{z_d-r\xi_d}{1-r\overline{\xi}_dz_d}
\right).
\]
In particular, $\varphi_r(w_r)=0$. Define $\rho_{r,d}(f)=\rho_d(f\circ\varphi_r^{-1})$ for $f\in H^\infty(\D^d)$. Since $\varphi_r$ is an automorphism of $\D^d$, it follows that $\rho_{r,d}$ is a unital contractive algebra homomorphism. Also, we have
\begin{equation}\label{rho-rd-formula}
	\rho_{r,d}(f)=
	\begin{pmatrix}
		f(w_r)I_2&0\\[2mm]
		(1-r^2)\displaystyle\sum_{j=1}^3
		\frac{\partial f}{\partial z_j}(w_r)W_j
		&f(w_r)I_2
	\end{pmatrix}.
\end{equation}
Consider the matrix-valued function $G_{r,d}=G\circ\varphi_r$, which is holomorphic on $\DC^d$. It is not difficult to see that $G_{r,d}(w_r)=0, \|G_{r,d}\|_{\infty,\DC^d}=1$ and
\[
(1-r^2)\frac{\partial G_{r,d}}{\partial z_j}(w_r)
=
\begin{cases}
	\displaystyle\frac{W_j}{\sqrt6},&1\leq j\leq3,\\[2mm]
	0,&4\leq j\leq d.
\end{cases}
\]
It follows from \eqref{rho-rd-formula} that $\rho_{r,d}^{(2)}(G_{r,d})=\rho_d^{(2)}(G)$. In particular,
\begin{align}\label{eqn_norm_Grd}
\|\rho_{r,d}^{(2)}(G_{r,d})\|=\|\rho_d^{(2)}(G)\|
=\sqrt{\frac32}>1
=\|G_{r,d}\|_{\infty,\DC^d}.
\end{align}
Thus, $\rho_{r, d}$ is a unital contractive algebra homomorphism that is not completely contractive. Now, we symmetrize $G_{r, d}$. A natural way to obtain a symmetric function from $G_{r,d}$ is to consider
\[
\sum_{\sigma\in S_d}G_{r,d}(\sigma^{-1}z).
\]
However, this sum need not have supremum norm at most one. We thus consider the weights $Q_d(\sigma^{-1}z)^N$ for $N \in \N$ and define a symmetric function from $G_{r,d}$ accordingly. The role of these weights in controlling the supremum norm
and preserving the analogous operator norm inequality \eqref{eqn_norm_Grd} shall become clear in the proofs of the subsequent lemmas. For $N\in\mathbb N$, define
\begin{equation}\label{HrdN-definition}
	H_{r,N, d}(z)
	=
	\sum_{\sigma\in S_d}
	Q_d(\sigma^{-1}z)^N
	G_{r,d}(\sigma^{-1}z),
	\qquad z\in\DC^d.
\end{equation}
Here, $\tau z=(z_{\tau(1)}, \dotsc, z_{\tau(d)})$ for every $\tau \in S_d$ and $z=(z_1, \dotsc, z_d) \in \C^d$. More explicitly, we have

\begin{small}
\begin{align*}
	H_{r,N,d}(z)
	=\frac{1}{(d+1)^N\sqrt{6}}
	\sum_{\sigma\in S_d}
	\left(1+\sum_{j=1}^d
	\overline{\xi}_jz_{\sigma^{-1}(j)}\right)^N	
	\left[
	\frac{z_{\sigma^{-1}(1)}-r\xi_1}
	{1-r\overline{\xi}_1z_{\sigma^{-1}(1)}}I_2
	+
	\frac{z_{\sigma^{-1}(2)}-r\xi_2}
	{1-r\overline{\xi}_2z_{\sigma^{-1}(2)}}U
	+
	\frac{z_{\sigma^{-1}(3)}-r\xi_3}
	{1-r\overline{\xi}_3z_{\sigma^{-1}(3)}}V
	\right]
\end{align*}
\end{small} 
\par \noindent for $z=(z_1,\dotsc,z_d)\in\mathbb D^d$. Here, $U$ and $V$ are the unitary matrices as in \eqref{eqn_U_V}. Evidently, $H_{r,N,d}$ is a $M_2(\mathbb C)$-valued rational function that is holomorphic on a neighbourhood of $\overline{\mathbb D}^{d}$ for every $r\in(0,1)$ and $N\in\mathbb N$. For every $\tau\in S_d$, we have
\[
	H_{r,N, d}(\tau^{-1}z)
	=
	\sum_{\sigma\in S_d}
	Q_d(\sigma^{-1}\tau^{-1}z)^N
	G_{r,d}(\sigma^{-1}\tau^{-1}z)
	=
	\sum_{\gamma\in S_d}
	Q_d(\gamma^{-1}z)^N
	G_{r,d}(\gamma^{-1}z)
	=H_{r,N, d}(z).
\]
Thus, $H_{r,N, d}$ is a symmetric matrix-valued function on $\DC^d$. We fix the above notations throughout the remainder of the article. To begin with, we present the following uniform norm estimate on the functions $H_{r, N, d}$ that holds for every $r \in (0, 1)$ and $N \in \mathbb N$.

\begin{lemma}\label{H-norm-d}
	There exists a constant $c_d\in(0,1)$ independent of $r$ and $N$ such that
	\[
	\left\|{H_{r,N, d}}\right\|_{\infty, \DC^d} \leq 1+(d!-1)c_d^N.
	\]
\end{lemma}

\begin{proof}
	For each $\tau\in S_d$, define
	$
	M_\tau(z)=
	\max\left\{
	\left|Q_d(\sigma^{-1}z)\right|: \sigma \in S_d, \sigma \neq \tau \right\}.
	$
	Since the coordinates of $\xi=(1,\omega,\dotsc,\omega^{d-1})$ are distinct, it follows that the $d!$ many points $\tau\xi$ for $\tau\in S_d$ are all distinct. Moreover, we have that $|Q_d(\sigma^{-1}\tau\xi)|=1$ if and only if $\sigma=\tau$. Consequently,
	$
	M_\tau(\tau\xi)<1.
	$
	For each $\tau\in S_d$, choose a number $\alpha_\tau$ such that $M_\tau(\tau\xi)<\alpha_\tau<1$. By continuity of $M_\tau$, there exists an open neighbourhood
	$O_\tau$ of $\tau\xi$ such that $M_\tau(z)<\alpha_\tau$ for every $z\in O_\tau$. Since the points in $\{\tau\xi: \tau\in S_d\}$ are all distinct, we can find open sets $V_\tau$ such that $\overline{V_\tau}\subset O_\tau$ and $\tau\xi\in V_\tau$. Also, the sets $\overline{V_\tau}$  are pairwise disjoint for $\tau\in S_d$. In particular, $M_\tau(z)\leq \alpha_\tau$ for every $z\in\overline{V_\tau}\cap\overline{\D}^{d}$. Now set
	\[
	K_0=\overline{\D}^{d}\setminus
	\bigcup_{\tau\in S_d}V_\tau.
	\]
	Evidently, $K_0$ is a compact set. Define
	$
	M(z)=\max\{|Q_d(\sigma^{-1}z)|: \sigma\in S_d\}$.
	We claim that $M(z)<1$ for every $z\in K_0$. Indeed, if
	$M(z)=1$, then $|Q_d(\sigma^{-1}z)|=1$ for some $\sigma\in S_d$. Thus, $\sigma^{-1}z=\xi$, that is, $z=\sigma\xi$, which is a contradiction since $\sigma\xi\in V_\sigma$. By continuity of $M$ and compactness of $K_0$, there exists $\alpha_0<1$ such that $M(z)\leq \alpha_0$ for $z\in K_0$. Choose
	$
	c_d=\max\{\alpha_0,\alpha_\tau:\tau\in S_d\}.
	$
	Evidently, $0<c_d<1$. We now estimate $H_{r,N, d}$. Let $z\in\overline{\D}^{d}$. Suppose $z\in V_\tau$ for some $\tau\in S_d$. Then
	\[
		H_{r,N, d}(z)
		=Q_d(\tau^{-1}z)^N G_{r,d}(\tau^{-1}z)
		+\sum_{\sigma\in S_d\setminus \{\tau\}}
		Q_d(\sigma^{-1}z)^N G_{r,d}(\sigma^{-1}z).
	\]
	Since $\|G_{r,d}\|_{\infty,\DC^d}=1$ and $|Q_d|\leq1$ on $\overline{\D}^{d}$, the first term has norm at most $1$. By above construction of $V_\tau$, each of the remaining $d!-1$ terms
	has norm at most $c_d^N$. Thus,
	$
	\|H_{r,N, d}(z)\|
	\leq 1+(d!-1)c_d^N.
	$
On the other hand, if $z\in K_0$, then the above construction of $K_0$ gives that $|Q_d(\sigma^{-1}z)|\leq c_d$ for every $\sigma\in S_d$. It then follows that
	\[
	\|H_{r,N, d}(z)\| \leq \sum_{\sigma\in S_d}
		|Q_d(\sigma^{-1}z)|^N
		\|G_{r,d}(\sigma^{-1}z)\|
		\leq d!c_d^N
		\leq 1+(d!-1)c_d^N.
	\]
In either case, $\|H_{r,N, d}(z)\|
	\leq 1+(d!-1)c_d^N$. Taking the supremum over $z\in\DC^d$, we have that
	\[
	\sup_{z\in\DC^d}\|H_{r,N, d}(z)\|
	\leq 1+(d!-1)c_d^N.
	\]
	Note that the constant $c_d$ depends only on $d$ and the chosen function
	$Q_d$. Consequently, the constant $c_d$ is independent of $r$ and $N$. The proof is now complete.
\end{proof}

For $N \geq 2$, we set $r_N=1-1\slash N^2$. We consider a sequence of operators $\{\rho_{r_N,d}^{(2)}(H_{r_N, N, d}): N \geq 2\}$. The following lemma shows that this sequence converges in the operator norm to $\rho_d^{(2)}(G)$.

\begin{lemma}\label{H-limit-d}
	For $N \geq 2$, let us denote by $r_N=1-1\slash N^2$ and $t_N=1-r_N^2$.  Then
	\[
	\lim_{N \to \infty} \rho_{r_N,d}^{(2)}(H_{r_N, N, d})
	= \rho_d^{(2)}(G),
	\]
where the convergence is in the operator norm.
\end{lemma}

\begin{proof}
Under the natural identification
$
\mathbb C^2\otimes(\mathbb C^2\oplus\mathbb C^2)
\cong
(\mathbb C^2\otimes\mathbb C^2)
\oplus
(\mathbb C^2\otimes\mathbb C^2)
$, we have for every matrix-valued holomorphic function $F=(f_{ij})_{i, j=1}^2$ on $\D^d$ that
	\[
	\rho_{r,d}^{(2)}(F)
	=
	\begin{pmatrix}
		F(w_r)\otimes I_2&0\\[2mm]
		(1-r^2)\displaystyle\sum_{j=1}^3
		\partial_jF(w_r)\otimes W_j&
		F(w_r)\otimes I_2
	\end{pmatrix},
	\]
	where the partial derivatives $\partial_j F$ are taken entry-wise. Thus, it is enough to prove that
	\begin{equation}\label{eqn_converge_2}
	H_{r_N, N, d}(w_{r_N})\to 0 \quad \text{and} \quad 
	t_N\partial_jH_{r_N, N, d}(w_{r_N})
	\to \partial_jG(0) \quad (1 \leq j \leq d).
	\end{equation}
Recall that
	$
	H_{r_N, N, d}(z)
	=
	\sum_{\sigma\in S_d}
	Q_d(\sigma^{-1}z)^N
	G_{r_N,d}(\sigma^{-1}z).
	$
	Since $G_{r_N,d}(w_{r_N})=G(0)=0$, we have
	\[
	H_{r_N, N, d}(w_{r_N})
	=
	\sum_{\substack{\sigma\in S_d\\\sigma\ne e}}
	Q_d(\sigma^{-1}w_{r_N})^N
	G_{r_N,d}(\sigma^{-1}w_{r_N}).
	\]
	For every $\sigma\ne e$, the point $\sigma^{-1}\xi$ is different from $\xi$ since the coordinates of $\xi$ are pairwise distinct. Thus,  $|Q_d(\sigma^{-1}\xi)|<1$ for every $\sigma \in S_d$ with $\sigma \neq e$. Since $w_{r_N}\to\xi$, the continuity arguments ensure the existence of  $q\in(0,1)$ such that
	\begin{align}\label{eqn_estimate_Q_d}
	|Q_d(\sigma^{-1}w_{r_N})|\leq q
	\end{align}
	for all sufficiently large $N$ and for every $\sigma\ne e$. Using $\|G_{r_N,d}\|_{\infty, \DC^d}=1$, we have
	\[
		\|H_{r_N, N, d}(w_{r_N})\|
		\leq
		\sum_{\substack{\sigma\in S_d\\\sigma\ne e}}
		|Q_d(\sigma^{-1}w_{r_N})|^N
		\|G_{r_N,d}(\sigma^{-1}w_{r_N})\|
		\leq (d!-1)q^N
	\]
	for all sufficiently large $N$. Therefore, $H_{r_N, N, d}(w_{r_N})\to 0$ as $N \to \infty$, which establishes the first convergence from \eqref{eqn_converge_2}.

	\smallskip 
	
	Next, fix $j\in\{1,\dotsc,d\}$. We first consider the identity-permutation term $Q_d(z)^NG_{r_N,d}(z)$. By the product rule, we have
	\[
		\partial_j\big(Q_d(z)^NG_{r_N,d}(z)\big)
		=NQ_d(z)^{N-1}
		(\partial_jQ_d(z))G_{r_N,d}(z)
		+Q_d(z)^N\partial_jG_{r_N,d}(z).
	\]
	Evaluating at $z=w_{r_N}$ and using
	$G_{r_N,d}(w_{r_N})=0$, we have
	\[
	t_N\partial_j\big(Q_d^NG_{r_N,d}\big)(w_{r_N})
	=
	t_NQ_d(w_{r_N})^N
	\partial_jG_{r_N,d}(w_{r_N}).
	\]
By the chain rule,
	\[
	\partial_jG_{r_N,d}(w_{r_N})
	=
	\begin{cases}
		\displaystyle
		\varphi'_{r_N,j}(r_N\xi_j)\partial_jG(0),
		&1\leq j\leq3,\\[2mm]
		0,&4\leq j\leq d.
	\end{cases}
	\]
	Since $\varphi'_{r_N,j}(r_N\xi_j)=1\slash (1-r_N^2)=1\slash t_N$, it follows that
	\begin{align}\label{eqn_esti_0}
	t_N\partial_j\big(Q_d^NG_{r_N,d}\big)(w_{r_N})
	=
	Q_d(w_{r_N})^N\partial_jG(0)=\left(1-\frac{d}{(d+1)N^2}\right)^N\partial_jG(0) \to \partial_jG(0)
		\end{align}
	as $N \to \infty$. We next consider a non-identity permutation
	$\sigma\in S_d$. By the product and chain rules,
	\begin{align}\label{eqn_2sum}
	& \quad \partial_j\left[
	 Q_d(\sigma^{-1}z)^NG_{r_N,d}(\sigma^{-1}z)
		\right] \notag \\
		&=NQ_d(\sigma^{-1}z)^{N-1}
		\partial_j[Q_d(\sigma^{-1}z)]
		G_{r_N,d}(\sigma^{-1}z)
		+Q_d(\sigma^{-1}z)^N
		\partial_j[G_{r_N,d}(\sigma^{-1}z)].
	\end{align}
	We estimate the two terms in the above summation at $z=w_{r_N}$. For the first term, it follows from the definition of $Q_d$ that
	\[
	|\partial_jQ_d(\sigma^{-1}z)|=\frac{1}{d+1} \qquad (1 \leq j \leq d).
	\]
Using \eqref{eqn_estimate_Q_d} and $\|G_{r_N, d}\|_{\infty, \DC^d}=1$, we have for sufficiently large $N$ that
\begin{align}\label{eqn_est_1}
\left\|
Nt_NQ_d(\sigma^{-1}w_{r_N})^{N-1}
		\partial_j[Q_d(\sigma^{-1}z)]_{z=w_{r_N}}
		G_{r_N,d}(\sigma^{-1}w_{r_N})
		\right\| \notag 
&	 \leq
		\frac{1}{d+1}Nt_Nq^{N-1}\\
		&=\frac{1}{d+1}\left(\frac2N-\frac1{N^3}\right)q^{N-1},
	\end{align}
	which converges to $0$ as $N \to \infty$. Let $\sigma\in S_d$. Then
	\[
	G_{r_N,d}(\sigma^{-1}z)
	=\frac{1}{\sqrt{6}}\sum_{k=1}^{3}
	\varphi_{r_N,k}\big((\sigma^{-1}z)_k\big)W_k
	=\frac{1}{\sqrt{6}}\sum_{k=1}^{3}
	\varphi_{r_N,k}\big(z_{\sigma^{-1}(k)}\big)W_k,
	\]
	where $(W_1, W_2, W_3)=(I_2, U, V)$ and $\sigma^{-1}z
=(z_{\sigma^{-1}(1)},\dotsc,z_{\sigma^{-1}(d)})$. By the chain rule, we have
\[
	\partial_j[G_{r_N,d}(\sigma^{-1}z)]
	=\frac{1}{\sqrt{6}}\sum_{k=1}^{3}
	\varphi'_{r_N,k}\big(z_{\sigma^{-1}(k)}\big)
	\partial_j(z_{\sigma^{-1}(k)})W_k
	=\frac{1}{\sqrt{6}}\sum_{k=1}^{3}
	\varphi'_{r_N,k}\big(z_{\sigma^{-1}(k)}\big)
	\delta_{j,\sigma^{-1}(k)}W_k,
\]
where the Kronecker delta function $\delta_{j,\sigma^{-1}(k)}$ is nonzero only when
$k=\sigma(j)$. Hence,
\[
\partial_j[G_{r_N,d}(\sigma^{-1}z)]
=
\begin{cases}
	\displaystyle
	\frac{1}{\sqrt{6}}
	\varphi'_{r_N,\sigma(j)}(z_j)W_{\sigma(j)},
	&\sigma(j)\in\{1,2,3\},\\[6pt]
	0,&\sigma(j)\notin\{1,2,3\}.
\end{cases}
\]
It is not difficult to see that $\varphi'_{r_N,k}(\zeta)
=(1-r_N^2)\slash 
(1-r_N\overline{\xi_k}\zeta)^2$ for $\zeta \in \D$. Then
\[
\left.\partial_j[G_{r_N,d}(\sigma^{-1}z)]
\right|_{z=w_{r_N}}
=
\begin{cases}
	\displaystyle
	\frac{1-r_N^2}
	{\sqrt{6}(1-r_N^2\overline{\xi_{\sigma(j)}}\xi_j)^2}
	W_{\sigma(j)},
	&\sigma(j)\in\{1,2,3\},\\[6pt]
	0,&\sigma(j)\notin\{1,2,3\}.
\end{cases}
\]
Since $|1-r_N^2\overline{\xi_{\sigma(j)}}\xi_j|
\geq 1-r_N^2$, we have
\[
(1-r_N^2)
\left\|
\left.\partial_j[G_{r_N,d}(\sigma^{-1}z)]
\right|_{z=w_{r_N}}
\right\|
\leq \frac{1}{\sqrt{6}}.
\]
Consequently, we have by \eqref{eqn_estimate_Q_d} that 	
	\begin{align}\label{eqn_est_2}
		\left\|
		t_NQ_d(\sigma^{-1}w_{r_N})^N
		\partial_j[G_{r_N,d}(\sigma^{-1}z)]
		\big|_{z=w_{r_N}}
		\right\|
		\leq\frac1{\sqrt6}q^N
		\to 0
\end{align}
as $N \to \infty$. 	Combining \eqref{eqn_2sum}--\eqref{eqn_est_2}, we have for every
$\sigma\ne e$ in $S_d$ and  $1\leq j\leq d$ that
	\begin{align}\label{eqn_esti_4}
		t_N\partial_j\left[
		Q_d(\sigma^{-1}z)^NG_{r_N,d}(\sigma^{-1}z)
		\right]_{z=w_{r_N}}
		\to 0
	\end{align}
as $N \to \infty$. Finally, we have for $1 \leq j \leq d$ that 
\begin{align*}
	t_N\partial_jH_{r_N, N, d}(w_{r_N})
	&=\sum_{\sigma\in S_d}
	t_N\partial_j[Q_d(\sigma^{-1}z)^N
	G_{r_N,d}(\sigma^{-1}z)]|_{z=w_{r_N}}\\
	&=	t_N\partial_j\big(Q_d^NG_{r_N,d}\big)(w_{r_N})+\sum_{\substack{\sigma\in S_d\\\sigma\ne e}}	t_N\partial_j[Q_d(\sigma^{-1}z)^N
	G_{r_N,d}(\sigma^{-1}z)]|_{z=w_{r_N}}\\
	& \to \partial_j G(0) \quad [\text{by \eqref{eqn_esti_0} and \eqref{eqn_esti_4}}]
\end{align*}
as $N \to \infty$, which proves the second assertion in \eqref{eqn_converge_2}. Since
	\begin{align*}
	\rho_{r_N,d}^{(2)}(H_{r_N, N, d})
	=
	\begin{pmatrix}
		H_{r_N, N, d}(w_{r_N})\otimes I_2&0\\[2mm]
		t_N\displaystyle\sum_{j=1}^3
		\partial_jH_{r_N, N, d}(w_{r_N})\otimes W_j&
		H_{r_N, N, d}(w_{r_N})\otimes I_2
	\end{pmatrix}.
	\end{align*}
	By \eqref{eqn_converge_2}, the two diagonal blocks converge to zero and the lower-left block entry converges to
	$
	\sum_{j=1}^3\partial_jG(0)\otimes W_j=
	\left(
	I_2\otimes I_2+
	U\otimes U+
	V\otimes V
	\right)\slash \sqrt{6}.
	$
	Consequently, we have
	\[
	\rho_{r_N,d}^{(2)}(H_{r_N, N, d})
	\to
	\begin{pmatrix}
		0&0\\[1mm]
		\displaystyle\frac1{\sqrt6}
		(I_2\otimes I_2+U\otimes U+V\otimes V)&0
	\end{pmatrix}
	=
	\rho_d^{(2)}(G).
	\]
	Since all these matrices act on a fixed finite-dimensional Hilbert space, convergence of the block operators implies convergence in operator norm. This completes the proof.
\end{proof}

Combining the above convergence result with the uniform estimate for $\|H_{r_N, N, d}\|_{\infty, \DC^d}$ from Lemma \ref{H-norm-d}, we have the following strict norm inequality, which plays a pivotal role in our main result.

\begin{proposition}\label{strict-gap-d}
	For all sufficiently large $N \in \mathbb N$, we have that
	$
	\left\|\rho_{r_N,d}^{(2)}(H_{r_N, N, d})\right\|
	>
	\left\|H_{r_N, N, d}\right\|_{\infty, \DC^d}.
	$
\end{proposition}

\begin{proof}
	It follows directly from Lemma \ref{H-limit-d} and \eqref{eqn_norm_Grd} that
	\[
	\left\|\rho_{r_N,d}^{(2)}(H_{r_N, N, d})\right\|
	\to \left\|\rho_d^{(2)}(G)\right\|=
	\sqrt{\frac32}>1
	\]
	as $N \to \infty$. On the other hand, Lemma \ref{H-norm-d} gives that
	\[
	\sup_{z\in\DC^d}\norm{H_{r_N, N, d}(z)}
	\leq 1+(d!-1)c_d^N
	\to 1
	\]
	as $N \to \infty$. Thus, the desired strict inequality holds for all sufficiently large $N$.
\end{proof}

To transfer the above strict norm inequality to the symmetrized polydisc $\G_d$, we use the symmetry of the functions $H_{r,N, d}$. In particular, the following lemma shows that each of function factors through the symmetrization map $\pi_d$, with the resulting function holomorphic on a neighbourhood of $\overline \D^d$. This shall provide a natural transition from the norm estimate on $\D^d$ to $\G_d$. 

\begin{lemma}\label{symmetric-factorization-d}
	For every $r\in(0,1)$ and $N\geq1$, there exists a function
	$F_{r,N, d}$, which is holomorphic on an open neighbourhood of
	$\Gamma_d$ such that $H_{r,N, d}=F_{r,N, d}\circ\pi_d$ on $\DC^d$.
\end{lemma}

\begin{proof}

The proof is simply an application of the Chevalley-Shephard-Todd
theorem as presented in \cite{Biswas_2022} (also see Lemma 6.7 in \cite{Koch}). Fix $r\in(0,1)$ and
$N\geq1$. By definition,
\[
H_{r,N, d}(z)
=
\sum_{\sigma\in S_d}
Q_d(\sigma^{-1}z)^N
G_{r,d}(\sigma^{-1}z).
\]
Evidently, $H_{r,N,d}$ is symmetric in its $d$-variables and holomorphic on a neighbourhood of $R\overline{\mathbb D}^d$ for every $R\in(1,1\slash r)$. To apply the analytic Chevalley-Shephard-Todd theorem from \cite{Biswas_2022}, we  recall that a pseudoreflection on $\mathbb C^d$ is a finite-order element $\rho\in\operatorname{GL}(d,\mathbb C)$ for which $\operatorname{rank}(I_d-\rho)=1$. A finite subgroup of $\operatorname{GL}(d,\mathbb C)$ generated by pseudoreflections is called a pseudoreflection group. Since every transposition is
a pseudoreflection of order two and transpositions generate $S_d$, the group $S_d$ is a finite pseudoreflection group (see Example 2.3 in \cite{Biswas_2022}). Following the convention in \cite{Biswas_2022}, its action on
$\mathbb C^d$ is defined by
$\sigma\cdot z=\sigma^{-1}(z)$, which induces the action
\[
(\sigma\cdot f)(z)
=f(\sigma^{-1}\cdot z)
=f(\sigma(z))
\]
on holomorphic functions $f:R\mathbb D^d\to\mathbb C$. The polydisc $R\mathbb D^d$ is invariant under this action. Also, a holomorphic function on $R\mathbb D^d$ is
$S_d$-invariant precisely when it is symmetric in its variables. For $1\leq j\leq d$, let $e_j$ denote the $j$th elementary symmetric polynomial. Let $\mathbb C[z_1,\dotsc,z_d]^{S_d}$ be the subalgebra of $\mathbb C[z_1,\dotsc,z_d]$ consisting of all polynomials
invariant under permutations of the variables. By the fundamental theorem of symmetric polynomials,
$
\mathbb C[z_1,\dotsc,z_d]^{S_d}
=\mathbb C[e_1,\dotsc,e_d].
$
Thus, $\{e_j: 1 \leq j \leq d\}$ is a homogeneous system of parameters (in the terminology of
\cite{Biswas_2022}) associated with $S_d$ and the corresponding polynomial map is precisely
$
\pi_d(z)=(e_1(z),\dotsc,e_d(z)).
$
Applying the analytic Chevalley-Shephard-Todd theorem (see Section 3.1.1 of \cite{Biswas_2022}) to each entry of $H_{r, N, d}$ gives a unique holomorphic map
$
F_{r,N, d}:\pi_d(R\mathbb D^d)\to M_2(\mathbb C)
$
such that
$
H_{r,N, d}=F_{r,N, d}\circ\pi_d
$
on $R\mathbb D^d$.  Since $\pi_d$ is a finite proper holomorphic mapping between the spaces of equal complex dimensions, it is an open map and so, $\pi_d(R\mathbb D^d)$ is open subset of $\C^d$. Also,
$
\Gamma_d=\pi_d(\overline{\mathbb D}^{\,d})
\subset \pi_d(R\mathbb D^d)$ and 
thus, $F_{r,N, d}$ is holomorphic on a neighbourhood of
$\Gamma_d$. The proof is now complete.
\end{proof}

We are now in a position to prove the main result of this article. The commuting $d$-tuple for which $\Gamma_d$ is a spectral set but not a complete spectral set, and the matrix-valued function
for which the matricial von Neumann inequality fails are defined below in \eqref{eqn_tuple} and \eqref{eqn_matrix_funct}, respectively.

\begin{theorem}\label{rational-dilation-Gd}
	Rational dilation fails on the symmetrized polydisc	$\mathbb G_d$ for every $d\geq3$.
\end{theorem}

\begin{proof}
	Choose $N$ sufficiently large so that Proposition
	\ref{strict-gap-d} holds. Put $r=r_N$ and $w_r=r\xi$, where
	$\xi=(1,\omega,\dotsc,\omega^{d-1})$ and $\omega=e^{2\pi i/d}$. Let $(T_1, \dotsc, T_d)=(\rho_{r,d}(z_1), \dotsc, \rho_{r,d}(z_d))$. Then 
	\[
	T_j=
	\begin{pmatrix}
		r\xi_j I_2&0\\
		(1-r^2)W_j&r\xi_j I_2
	\end{pmatrix}
	\quad (1 \leq j \leq 3) \quad \text{and}
	\quad
	T_j=r\xi_j I_4
	\quad (4 \leq j \leq d),
	\]
where $W_1, W_2, W_3$ are unitary matrices as in \eqref{eqn_U_V} and the subsequent line. We now define the commuting $d$-tuple on $\C^4$ that serve as our counterexample for which $\Gamma_d$ is a spectral set but not a complete spectral set. Consider
	\begin{align}\label{eqn_tuple}
\underline{S}=(S_1, \dotsc, S_d)=\left(e_1(T_1,\dotsc,T_d),\dotsc, e_d(T_1, \dotsc, T_d)\right),
	\end{align}
	where $e_k$ denotes the $k$-th elementary symmetric polynomial for $1 \leq k \leq d$. Since $\rho_{r,d}$ is an algebra homomorphism, the operators $T_1,\dotsc,T_d$ commute. Consequently, $\underline S$ is a commuting $d$-tuple acting on $\C^4$. We show that $\Gamma_d$ is a spectral
	set for $\underline S$. Since each $T_j$ is a contraction, it follows that $\sigma_T(T_1, \dotsc, T_d) \subseteq \DC^d$ and by spectral mapping principle, we have
	\[
	\sigma_T(S_1, \dotsc, S_d)=\sigma_T(\pi_d(T_1, \dotsc, T_d))=\pi_d(\sigma_T(T_1, \dotsc, T_d)) \subseteq \pi_d(\DC^d)=\Gamma_d.
	\]
	Now, let $f$ be a rational function holomorphic on a
	neighbourhood of $\Gamma_d$. Define $g=f\circ\pi_d$. Then $g$ is holomorphic on a neighbourhood of
	$\overline{\mathbb D}^{\,d}$. By holomorphic functional calculus,
	$
	f(\underline S)
	=g(T_1,\dotsc,T_d)
	=\rho_{r,d}(g).
	$
	Since $\rho_{r,d}$ is contractive, we have that
	\[
		\|f(\underline S)\|
		=\|\rho_{r,d}(f\circ\pi_d)\|
		\leq \sup_{z\in\mathbb DC^d}|f(\pi_d(z))|
		=\sup_{w\in\Gamma_d}|f(w)|
	\]
	and thus $\Gamma_d$ is a spectral set for $\underline S$. We next show that $\Gamma_d$ is not a complete spectral set for $\underline S$. By Lemma \ref{symmetric-factorization-d}, there exists a holomorphic function 
	\begin{align}\label{eqn_matrix_funct}
		F_{r,N, d}: \Gamma_d \to M_2(\C) \quad \text{such that} \quad 	H_{r,N, d}=F_{r,N, d}\circ\pi_d.
	\end{align}
We show that the matricial von Neumann inequality fails for the function $F_{r,N,d}$. As $\Gamma_d$ is polynomially convex (see \cite{Edigarian}) and $F_{r,N, d}$ is holomorphic on $\Gamma_d$, we can apply Oka-Weil theorem (see CH-7 of \cite{Oka-Weil}) entry-wise and obtain a sequence of $M_2(\mathbb C)$-valued polynomials $P_n$ converging uniformly to $F_{r,N, d}$ on $\Gamma_d$. It follows from the theory of uniform algebras that the sequence $P_n(\underline S)$ converges to $F_{r, N, d}(\underline S)$ in the operator norm. Write
	\[
	P_n(w)=\sum_{\alpha}A_{\alpha,n}w^\alpha,
	\qquad A_{\alpha,n}\in M_2(\mathbb C),
	\]
	where each sum is finite. Here, we denote by $w^\alpha=w_1^{\alpha_1}\dotsc w_d^{\alpha_d}$ for $w=(w_1, \dotsc, w_d) \in \C^d$ and $\alpha=(\alpha_1, \dotsc, \alpha_d) \in \N^d$. Note that  $S_j=e_j(T_1,\dotsc,T_d)=\rho_{r,d}(e_j)$ for $1 \leq j \leq d$. Since $\rho_{r,d}$ is an algebra homomorphism and $\rho_{r,d}^{(2)}=\operatorname{id}_{M_2(\C)}\otimes\rho_{r,d}$, we have
	\begin{align}\label{eqn_315}
		P_n(\underline S)
		=\sum_{\alpha}A_{\alpha,n}\otimes
		S_1^{\alpha_1}\cdots S_d^{\alpha_d}
		=\sum_{\alpha}A_{\alpha,n}\otimes
		\rho_{r,d}(e_1)^{\alpha_1}\cdots
		\rho_{r,d}(e_d)^{\alpha_d} \notag 
		&=\sum_{\alpha}A_{\alpha,n}\otimes
		\rho_{r,d}(e_1^{\alpha_1}\cdots e_d^{\alpha_d}) \notag\\
		&=\rho_{r,d}^{(2)}
		\left(\sum_{\alpha}A_{\alpha,n}
		e_1^{\alpha_1}\cdots e_d^{\alpha_d}\right)\notag\\
		&=\rho_{r,d}^{(2)}(P_n\circ\pi_d).
	\end{align}
	Since $\pi_d(\DC^d)=\Gamma_d$, the
	uniform convergence of $P_n$ to $F_{r,N, d}$ on
	$\Gamma_d$ and the continuity of the symmetrization map $\pi_d$ imply that
	$
	P_n\circ\pi_d\to
	F_{r,N, d}\circ\pi_d
	$
	uniformly on $\overline{\mathbb D}^d$. Passing to the limit
	in \eqref{eqn_315} gives that
	$
		F_{r,N, d}(\underline S)
		=\rho_{r,d}^{(2)}
		\big(F_{r,N, d}\circ\pi_d\big)
		=\rho_{r,d}^{(2)}(H_{r,N, d}).
	$
It now follows from Proposition \ref{strict-gap-d} that 
	\begin{equation}\label{eqn_final}
	\|F_{r,N, d}(\underline S)\|
		=\|\rho_{r,d}^{(2)}(H_{r,N, d})\|
		>
		\|H_{r,N, d}\|_{\infty, \DC^d}
		=
	\|F_{r,N, d}\|_{\infty, \Gamma_d}.
	\end{equation}
Suppose rational dilation holds on $\mathbb G_d$ for $d \geq 3$. Then 
\begin{align}\label{eqn_final_II}
\|f(\underline{S})\| \leq \|f\|_{\infty, \Gamma_d}	
\end{align}
for every $f=[f_{ij}]_{i, j=1}^n \in M_n(\operatorname{Rat}(\Gamma_d))$ and $n \in \N$. Since $\Gamma_d$ is a polynomially convex set (see \cite{Edigarian}), it follows from Oka-Weil theorem (see CH-7 of \cite{Oka-Weil}) that the matricial von Neumann inequality \eqref{eqn_final_II} holds for every matrix-valued function holomorphic on a neighbourhood of $\Gamma_d$. In particular, it holds for the map $F_{r,N,d}$, which is a contradiction to \eqref{eqn_final}. Consequently, the rational dilation fails on $\G_d$ for $d \geq 3$. The proof is now complete.
\end{proof} 

\section{Failure of rational dilation on the domains $\Theta(m,p,d)$ for $d \geq 3$}\label{sec_04}

\noindent In this section, we consider a family of domains $\left\{\Theta(m,p,d): m, p, d \in \N, p\mid m\right\}$ that generalizes the symmetrized polydisc $\G_d$. Here, $p\mid m$ denotes that $p$ divides $m$. Each of the domains $\Theta(m, p, d)$ is defined as image of the polydisc $\D^d$ under a certain map associated with a family of complex reflection groups $\{G(m,p,d): m, p, d \in \N, p\mid m\}$. We briefly explain it here. Let $m,p,d\in\mathbb N$ with $p\mid m$ and let $\omega_m=e^{2\pi i/m}$. The complex reflection group $G(m,p,d)$ consists of all monomial matrices whose nonzero entries are $m$-th roots of unity and whose product is an $(m/p)$-th root of unity. The group $G(m,p,d)$ acts on $\mathbb C^d$ via the action
$
\sigma\cdot z=\sigma^{-1}z.
$
For further details on the group $G(m,p,d)$, the reader is referred to Chapter 2 of \cite{Lehrer}.  We now consider the map
\[
\theta_{m,p,d}(z)=\big(
e_1(z_1^m,\dotsc,z_d^m),\dotsc,
e_{d-1}(z_1^m,\dotsc,z_d^m),
(z_1\cdots z_d)^{m/p}
\big)
\]
for $z=(z_1, \dotsc, z_d) \in\mathbb C^d$. The domain $\Theta(m, p, d)$ is given by
\[
\Theta(m,p,d)=\theta_{m,p,d}(\mathbb D^d)
\]
with $m, p \in \N$ satisfying $p\mid m$.  The domain $\Theta(1, 1, d)$ with $d>1$ coincides with the symmetrized polydisc $\G_d$. The map $\theta_{m, p, d}: \C^d \to \C^d$ is a proper holomorphic map and the closure of $\Theta(m, p, d)$ is polynomially convex. The reader is referred to \cite{Gargi-Subrata, Biswas_2024} for a detailed study of these domains.

\smallskip

In this section, we prove that the rational dilation fails on $\Theta(m,p,d)$ whenever $d\geq 3$. The proof follows the same construction as in the case of $\G_d$ in Section \ref{sec_03}. We give the necessary modifications arising from the group action of $G(m, p, d)$ and its associated map $\theta_{m, p, d}$. Fix $d \geq 3$ and $m, p \in \N$ such that $p \mid m$. We can now proceed with the first modification in the construction. In the symmetrized polydisc $\G_d$ case, the point $\xi\in\mathbb T^d$ was chosen to have distinct coordinates. In the present setting, we choose $\xi=(\xi_1, \dotsc, \xi_d)\in\mathbb T^d$ such that the only element $\sigma \in G(m, p, d)$ that satisfies $\sigma\cdot\xi=\xi$ is the identity element in $G(m, p, d)$. Such a point exists as $G(m,p,d)$ is a finite group and the fixed-point set of each non-identity element is a proper subset of $\mathbb T^d$. We now define
\[
Q(m,p,d)(z)=(1+\overline{\xi}_1z_1+\dotsc+\overline{\xi}_dz_d)\slash (d+1)
\]
for $z=(z_1, \dotsc, z_d) \in \C^d$, which is an analog of the polynomial map $Q_d$ as in \eqref{peak-function-d}. Evidently, $|Q(m,p,d)(z)|\leq 1$ for every $z\in\overline{\mathbb D}^{\,d}$ and the equality holds if and only if $z=\xi$. Define
\[
H_{r,N}(m,p,d)(z)
=
\sum_{\sigma\in G(m,p,d)}
Q(m,p,d)(\sigma\cdot z)^N
G_{r,d}(\sigma\cdot z)
\]
for $r \in (0, 1), N \in \N$ and $z \in \DC^d$. The above map is an analog of the function $H_{r, N, d}$ from \eqref{HrdN-definition}. It is easy to see that $H_{r,N}(m,p,d)$ is a $G(m,p,d)$-invariant matrix-valued function on $\DC^d$ in the sense that $H_{r,N}(m,p,d)(z)=H_{r,N}(m,p,d)(\sigma.z)$ for every $\sigma \in G(m, p, d)$ and $z \in \DC^d$. We fix the above notations throughout the remainder of this section. To begin with, we note that there exists a constant $c_{m,p,d}\in(0,1)$ independent of $r$ and $N$ such that
\begin{align}\label{H-norm-d-II}
	\left\|H_{r,N}(m,p,d)\right\|_{\infty,\DC^d}
	\leq
	1+\left(|G(m, p, d)|-1\right)c_{m,p,d}^N,
\end{align}
for every $r\in(0,1)$ and $N\in\mathbb N$. Here, $|G(m, p, d)|$ is the order of the group $G(m, p, d)$. The estimate \eqref{H-norm-d-II} follows from the similar arguments as in Lemma \ref{H-norm-d} with the group $S_d$ replaced by $G(m,p,d)$. Following the proof of Lemma \ref{H-limit-d}, it can be easily proved that
\begin{align}\label{eqn_limit}
	\lim_{N\to\infty}
	\rho_{r_N,d}^{(2)}\big(H_{r_N,N}(m,p,d)\big)
	=
	\rho_d^{(2)}(G),
\end{align}
where $r_N=1-1\slash N^2, t_N=1-r_N^2$ and $w_{r_N}=r_N\xi$ for $N \geq 2$.  As in the proof of Lemma \ref{H-limit-d}, one simply shows that  $H_{r_N,N}(m,p,d)(w_{r_N})\to 0$ and $t_N\partial_j H_{r_N,N}(m,p,d)(w_{r_N}) \to \partial_jG(0)$ (as $N \to \infty$) in the operator norm for $1 \leq j \leq d$. In fact, the only necessary changes appear when estimating the derivatives for which one uses the explicit action of $G(m,p,d)$ and the corresponding function $Q(m,p,d)$. It now follows from \eqref{eqn_norm_Grd}, \eqref{H-norm-d-II} and \eqref{eqn_limit} that 
\begin{align}\label{eqn_403}
	\left\|\rho_{r_N,d}^{(2)}\big(H_{r_N,N}(m,p,d)\big)\right\|>\left\|H_{r,N}(m,p,d)\right\|_{\infty,\DC^d}
\end{align}
for all sufficiently large $N$. The strict inequality \eqref{eqn_403} is an analog of Proposition \ref{strict-gap-d}. We now transfer this inequality to the domain $\Theta(m, p, d)$. To do so, we need a factorization of $H_{r,N}(m,p,d)$ through the map $\theta_{m,p,d}$, which is analogous to Lemma \ref{symmetric-factorization-d}. Indeed, the argument in this direction is same as that in the proof of Lemma \ref{symmetric-factorization-d}. The only change is that we use the Chevalley-Shephard-Todd theorem for the group $G(m,p,d)$ in place of the symmetric group $S_d$.  Since $H_{r,N}(m,p,d)$ is $G(m,p,d)$-invariant and holomorphic on $R\mathbb D^d$ for some $R>1$, it follows that there exists a holomorphic function $F_{r,N}(m,p,d)$ on a neighbourhood of $\overline{\Theta(m,p,d)}$ such that
\begin{align}\label{eqn_factorII}
	H_{r,N}(m,p,d)=F_{r,N}(m,p,d)\circ\theta_{m,p,d}
	\quad\text{on }\DC^d.
\end{align}
We are now in a position to prove the following result.

\begin{theorem}
	Rational dilation fails on the domain $\Theta(m, p, d)$ for $d \geq 3$ and $m, p \in \N$ with $p \mid m$. 
\end{theorem}

\begin{proof}
	Choose $N \in \N$ sufficiently large so that \eqref{eqn_403} holds. Put
	$r=1-1\slash N^2$ and let
	$
	(T_1,\dotsc,T_d)
	=
	\big(\rho_{r,d}(z_1),\dotsc,\rho_{r,d}(z_d)\big).
	$
	Consider the commuting $d$-tuple
	\[
	\underline S=(S_1,\dotsc,S_d)
	=\theta_{m,p,d}(T_1,\dotsc,T_d).
	\]
	Since $\rho_{r,d}$ is a contractive homomorphism, the same argument as in the proof of Theorem \ref{rational-dilation-Gd} shows that $\overline{\Theta(m,p,d)}$ is a spectral set for $\underline S$. It follows from \eqref{eqn_factorII} that there exists a holomorphic function $F_{r,N}(m,p,d)$ on a neighbourhood of $\overline{\Theta(m,p,d)}$ such that
	\[
	H_{r,N}(m,p,d)=F_{r,N}(m,p,d)\circ\theta_{m,p,d} \quad \text{on $\DC^d$}.
	\]
	Following the same arguments as in the proof of Theorem \ref{rational-dilation-Gd} and using the polynomial convexity of $\overline{\Theta(m,p,d)}$ (see \cite{Biswas_2024}), it follows that
	$
	F_{r,N}(m,p,d)(\underline S)
	=
	\rho_{r,d}^{(2)}(H_{r,N}(m,p,d)).
	$
	By \eqref{eqn_403}, we have
	\[
	\|F_{r,N}(m,p,d)(\underline S)\|=\|\rho_{r,d}^{(2)}(H_{r,N}(m,p,d))\|
	>\left\|H_{r,N}(m,p,d)\right\|_{\infty,\DC^d}
	=\|F_{r,N}(m,p,d)\|_{\infty,\overline{\Theta(m,p,d)}}.
	\]
	Hence, $\overline{\Theta(m,p,d)}$ is not a complete spectral set for $\underline S$. The proof is now complete.
\end{proof}

\vspace{0.1cm}

\noindent \textbf{Funding.} The first named author is supported by the `Core Research Grant (CRG)' with Award No. CRG/2023/005223 of Anusandhan National Research Foundation (ANRF), Govt. of India. The second named author is supported via the Postdoctoral Fellowship (Ref. No. 0204/9(10)/2026-R\&D-II/4805) awarded by the National Board for Higher Mathematics (NBHM), Govt. of India.

\end{document}